\documentclass{amsart}
\usepackage{geometry}
\usepackage{graphicx}
\usepackage{amsrefs}
\usepackage[colorlinks]{hyperref}
\usepackage{mathpazo}

\newtheorem{theorem}{Theorem}[section]
\newtheorem{corollary}[theorem]{Corollary}
\newtheorem{lemma}[theorem]{Lemma}
\newtheorem{proposition}[theorem]{Proposition}
\theoremstyle{definition}
\newtheorem{definition}[theorem]{Definition}
\newtheorem{remark}[theorem]{Remark}
\newtheorem{example}[theorem]{Example}

\numberwithin{equation}{section}

\begin{document}
\title{Enhancements of the rotation number and the Thurston-Bennequin number via GL-racks}
\author{Zhiyun Cheng}
\address{School of Mathematical Sciences, Laboratory of Mathematics and Complex Systems, MOE, Beijing Normal University, Beijing 100875, China}
\email{czy@bnu.edu.cn}
\author{Zhiyi He}
\address{School of Mathematical Sciences, Beijing Normal University, Beijing 100875, China}
\email{202321130080@mail.bnu.edu.cn}
\subjclass[2020]{57K12, 57K33}
\keywords{GL-rack, rotation number, Thurston-Bennequin number}
\begin{abstract}
We construct separate enhancements for the Thurston-Bennequin number $tb$ and the rotation number $rot$ using GL-racks.
\end{abstract}
\maketitle

\section{Introduction}\label{section1}
A quandle, which is a set equipped with a binary operation satisfying three axioms inspired by the Reidemeister moves, was independently introduced by Joyce in \cite{Joy1982} and Matveev in \cite{Mat1982}. Over the past four decades, quandle and its related algebraic structures have been extensively investigated. For example, for any codimension two knot, the fundamental rack was introduced in \cite{FR1992}. It turns out that the fundamental rack contains more information than the fundamental group. As an enhancement of the quandle coloring invariant, which counts the number of homomorphisms from the fundamental quandle to a fixed finite quandle, the quandle cocycle invariant was defined by Carter et al. in \cite{CJKLS2003}. For example, although the right-handed trefoil knot share the same fundamental quandle with that of the left-handed trefoil knot, they can be distinguished by using some special quandle 3-cocycle \cite{RS2002}. Subsequently, the quandle homotopy invariant was introduced by Nosaka in \cite{Nos2011}, from which one may recover the quandle cocycle invariant.

Over the past a few years, quandle theory has been widely applied to the study of Legendrian knots. Roughly speaking, just like the fundamental group, the fundamental quandle of a Legendrian knot encodes only the information of its underly topological knot type and fails to capture its features in contact topology. The first Legendrian knot invariant of this kind is the Legendrian rack introduced by Kulkarni and Prathamesh in \cite{KP2017}, which was later extended by Ceniceros, Elhamdadi and Nelson in \cite{CEN2021}. The main idea behind the definition of the Legendrian rack defined by Ceniceros, Elhamdadi and Nelson is to assign a Legendrian map $f$ to each cusp in the front projection. Thereafter, by distinguishing between upward cusps and downward cusps, the generalized Legendrian rack, or GL-rack for short, was independently introduced by Kimura in \cite{Kim2023} and Karmakar, Saraf, Singh in \cite{KSS2026}. This algebraic structure designed for Legendrian knots has attracted considerable attention over the past two years. For example, the algebraic aspects of GL-racks was intensively investigated by Ta in \cite{Ta2025}. In our previous work \cites{CH2025}, we proved that the GL-rack of a Legendrian knot determines the Thurston-Bennequin number and the rotation number up to the sign. Conversely, it was proved in \cite{CH2026} that two Legendrian knots with the same classical invariants have equivalent coloring invariants with respect to any given finite GL-rack.

The main aim of this paper is to introduce an enhanced version for the Thurston-Bennequin number and the rotation number respectively by using GL-racks. As an analogue of the quandle cocycle invariant, which assigns a Boltzmann weight to each crossing point, for a fixed GL-rack coloring we assign a weight to every cusp and crossing point, such that the original counting over cusps and crossing points is converted into a weighted sum. Several concrete examples are provided to show that the enhanced version is strictly stronger than the original one. 

The rest of this paper is arranged as follows. In Section \ref{section2}, we give a quick review of the basics of the quandle theory and Legendrian knot theory. An enhancement of the rotation number is defined in Section \ref{section3} and an enhancement of the Thurston-Bennequin number is discussed in Section \ref{section4}. Section \ref{section5} is devoted to discuss some basic properties of these enhancements.

\section{GL-racks and Legendrian knots}\label{section2}
\subsection{A quick introduction to GL-rack}\label{subsection2.1}
\begin{definition}[\cite{Joy1982,Mat1982}]
A set $X$ equipped with a binary operation $\ast: X\times X\to X$ is called a \emph{quandle}, if the following three conditions hold:
\begin{enumerate}
\item $\forall a\in X, a\ast a=a$;
\item $\forall b, c\in X, \exists ! a\in X$ such that $a\ast b=c$;
\item $\forall a, b, c\in X, (a\ast b)\ast c=(a\ast c)\ast(b\ast c)$.
\end{enumerate}
\end{definition}

\begin{remark}
If $(X, \ast)$ only satisfies the second and the third conditions, then $(X, \ast)$ is said to be a \emph{rack}.
\end{remark}

\begin{figure}[h]
\centering
\includegraphics{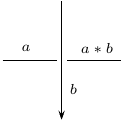}
\caption{The quandle coloring condition at a crossing}
\label{figure1}
\end{figure}

The three conditions in the definition of quandle correspond to the three Reidemeister moves in knot theory. Therefore, for a finite quandle $X$, counting the colorings that assign an element of $X$ to each arc of a knot diagram, with the condition at each crossing point as illustrated in Figure \ref{figure1}, defines an integer-valued knot invariant.

\begin{example}
We present two examples of quandles.
\begin{enumerate}
\item Let $X=\mathbb{Z}_n=\{[0], [1], \cdots, [n-1]\}$ with the binary operation $[a]\ast [b]=[2b-a]$. Then $(X, \ast)$ is called the \emph{dihedral quandle}.
\item Let $X=\mathbb{Z}[t, t^{-1}]$, for two elements $f(t), g(t)\in X$, we define
\begin{center}
$f(t)\ast g(t)=tf(t)+(1-t)g(t)$.
\end{center}
Then $(X, \ast)$ is a quandle, which is called the \emph{Alexander quandle}.
\end{enumerate}
\end{example}

\begin{remark}
The dihedral quandle and the Alexander quandle lead to the Fox $n$-coloring invariant and Alexander polynomial, respectively.
\end{remark}

Now we turn to the definition of GL-rack. Roughly speaking, a GL-rack is a rack $(X, \ast)$ equipped with two rack automorphisms $u, d: X\to X$, where $u$ and $d$ correspond to upward cusps and downward cusps, respectively. Similar to the definition of quandle, all the conditions in the definition of GL-rack are derived from the Legendrian Reidemeister moves of the front diagrams of Legendrian knots. The precise definition is given as follows.

\begin{definition}[\cite{Kim2023,KSS2026}]\label{definition2.5}
A quadruple $(X, \ast, u, d)$ is a \emph{generalized Legendrian rack}, or \emph{GL-rack} for short, if
\begin{enumerate}
\item $(X, \ast)$ is a rack;
\item $\forall x\in X, ud(x\ast x)=du(x\ast x)=x$;
\item $\forall x, y\in X, u(x\ast y)=u(x)\ast y, d(x\ast y)=d(x)\ast y$;
\item $\forall x, y\in X, x\ast u(y)=x\ast d(y)=x\ast y$.
\end{enumerate}
\end{definition}

\begin{remark}\label{remark2.6}
Here we have several remarks.
\begin{itemize}
\item We say a GL-rack $(X, \ast, u, d)$ is a \emph{GL-quandle}, if $(X, \ast)$ is a quandle. Note that in this case, the second condition above tells us that $ud(x)=du(x)=x$, which implies that $u$ and $d$ are inverses of each other.
\item The two maps $u, d: X\to X$ are both automorphisms of $(X, \ast)$. First, according to the last two conditions in the definition, it is easy to conclude that
\begin{center}
$u(x\ast y)=u(x)\ast y=u(x)\ast u(y)$ and $d(x\ast y)=d(x)\ast y=d(x)\ast d(y)$.
\end{center}
In order to see that $u$ and $d$ are both bijections, let us use $\Delta$ to denote the map from $X$ to itself which sends $x$ to $x\ast x$. It was proved in \cite[Proposition 1.5]{Szy2018} that $\Delta$ actually is a rack automorphism of $X$. In particular, it is a bijection. Now the second condition implies that $ud\Delta(x)=du\Delta(x)=d\Delta u(x)=x$, which implies that $u$ and $d\Delta$ are both bijections. It follows that $u$ and $d$ are both rack automorphisms of $X$.
\item We remark that actually the definition of GL-rack given above can be simplified as follows: a rack $(X, \ast)$ with automorphism $u$ is a GL-rack if $u(x\ast y)=u(x)\ast y$ for all $x, y\in X$. Here the other automorphism $d$ can be defined as $d(x)=\Delta^{-1}u^{-1}(x)$. The reader is referred to \cite{Ta2025} for more details.
\item The two automorphisms $u$ and $d$ commutes with each other. For any $x\in X$, the second condition implies that
\begin{center}
$ud(x\ast x)=du(x\ast x) \Rightarrow ud(x)\ast x=du(x)\ast x \Rightarrow ud(x)=du(x)$.
\end{center}
\end{itemize}
\end{remark}

\begin{example}\label{example2.7}
We end this subsection with two examples of GL-racks.
\begin{enumerate}
\item Any rack $(X, \ast)$ equipped with trivial automorphisms $u=d=\operatorname{id}_X$ is a GL-rack.
\item Let $X$ be a set and $\sigma$ a permutation on X, then $(X, \ast, u, d)$ is a GL-rack if we set $x\ast y=\sigma(x)$ and $u, d$ satisfy the condition $ud=\sigma^{-1}$. We call this kind of GL-rack a \emph{permutation GL-rack}.
\end{enumerate}
\end{example}

\subsection{Legendrian knots and classical invariants}\label{subsection2.2}
\begin{figure}[h]
\centering
\includegraphics{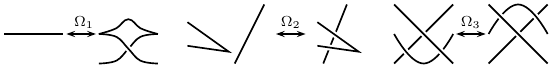}
\caption{Legendrian Reidemeister moves}
\label{figure2}
\end{figure}

Consider $\mathbb{R}^3$ with the standard contact structure $\xi_{\text{Std}}=\operatorname{span}\{\frac{\partial}{\partial y}, \frac{\partial}{\partial x}+y\frac{\partial}{\partial z}\}$, given by the kernel of the 1-form $\alpha_{\text{Std}}=dz-ydx$. A \emph{Legendrian knot} is an smoothly embedded $S^1$ in $\mathbb{R}^3$ such that at each point of the knot the tangent vector lie in the corresponding contact plane. Two Legendrian knots are said to be \emph{equivalent} (also known as \emph{Legendrian isotopic}) if they are related by a Legendrian isotopy, i.e. every knot in the isotopy connecting them is a Legendrian knot. For a given Legendrian knot, its image under the front projection $F(x, y, z)=(x, z)$ gives rise to the front diagram of it. Note that in a front diagram, the stand with lower slope at each crossing is always the over-strand and there is no vertical tangencies. In particular, the front diagram is an immersion except at an even number of cusps. Analogous to the Reidemeister moves in classical knot theory, two front diagrams represent equivalent Legendrian knot if and only if they are related by a sequence of Legendrian Reidemeister moves, see Figure \ref{figure2}.

One approach to classify Legendrian knots is to introduce invariants for Legendrian knots. Let $K$ be a Legendrian knot and $D$ a front diagram of it, we use $u(D)$ and $d(D)$ to denote the number of upward cusps and the number of downward cusps. As usual, we use $w(D)$ to denote the writhe of $D$, which is defined as the number of positive crossings minus the number of negative crossings. For Legendrian knots, there are three classical invariants:
\begin{itemize}
  \item the topological knot type $\mathcal{T}(K)$: the topological isotopy type of the underly knot; 
  \item the rotation number (also known as the Maslov number) $r(D)=\frac{d(D)-u(D)}{2}$, which measures the winding number of the tangent vector of $K$ under the Lagrangian projection $L: (x, y, z)\to (x, y)$;
  \item the Thurston-Bennequin number $tb(D)=w(D)-\frac{d(D)+u(D)}{2}$, which measures the linking number between $K$ and a copy of it pushed off in a direction that is transverse to the contact plane.
\end{itemize}

\begin{figure}[h]
\centering
\includegraphics{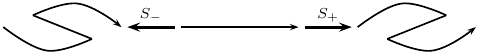}
\caption{Stabilizations in the front diagram}
\label{figure3}
\end{figure}

It is not difficult to observe that both $r(D)$ and $tb(D)$ are preserved under the Legendrian Reidemeister moves illustrated in Figure \ref{figure2}. Thus, they are both Legendrian knot invariants so we are safe to use $r(K)$ and $tb(K)$ to denote them, respectively. For some topological knot types, which are called \emph{Legendrian simple}, their Legendrian isotopy types are classified by their rotation numbers and Thurston-Bennequin numbers. These examples include the unknot \cite{EF2009}, the figure eight knot, torus knots \cite{EH2001}, $(p, q)$-cable links \cite{DG2007}, and twist knots $K_m$ $(m\geq-3)$ \cite{ENV2013}. It is known that when $m\leq-4$, twist knots $K_m$ are not Legendrian simple \cite{EFM2001}. It is worth pointing out that $K_{-4}$ is the first example of Legendrian nonsimple knot, which was independently proved by Eliashberg \cite{Eli1998} and Chekanov \cite{Che2002}. Although classical invariants are not complete invariants of Legendrian knots, they determine Legendrian knots to a considerable extent. For example, Fuchs and Tabachnikov proved that Legendrian knots with the same classical invariants cannot be distinguished by finite type Legendrian knot invariants \cite[Theorem 1.1]{FT1997}. Moreover, if two Legendrian knots have the same topological knot type, then they are Legendrian isotopic after some stabilizations \cite[Theorem 4.4]{FT1997}. Here a stabilization is a well-defined local operation on front diagrams which replaces a strand with a zig-zag, see Figure \ref{figure3}.

\begin{figure}[h]
\centering
\includegraphics{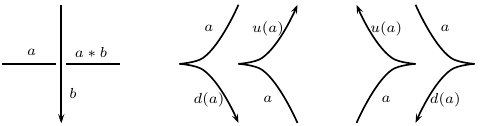}
\caption{Coloring rules of GL-racks}
\label{figure4}
\end{figure}

Now we explain how to use the notion of GL-rack to define a Legendrian knot invariant. Let $(X, \ast, u, d)$ be a finite GL-rack and $D$ a front diagram of a Legendrian knot $K$, by a \emph{$X$-coloring} we mean an assignment of elements of $X$ to every arc of $D$, subject to the relations described in Figure \ref{figure4}. Here an arc is referred to a segment of $D$ between two undercrossings, or an undercrossing and a cusp, or two cusps.

The conditions in the definition of GL-rack guarantee that the number of colorings Col$_X(K)$ is invariant under the Legendrian Reidemeister moves. On the other hand, similar to the fundamental quandle of a knot, one can define the fundamental GL-rack GLR$_K$ for a given Legendrian knot $K$. Comparing with the fundamental quandle which only encodes the information of topological knot type, the fundamental GL-rack contains some information derived from the contact structure, see \cite{KSS2026} for some concrete examples. We remark that the coloring number Col$_X(K)$ can be reinterpreted as $|\operatorname{Hom}(\text{GLR}_K, X)|$. The reader is referred to \cite{CH2025,CH2026} for further details on the relationship between classical invariants and fundamental GL-racks of Legendrian knots.

\section{An enhancement of the rotation number}\label{section3}
Let $(X, \ast, u, d)$ be a finite GL-rack, $G$ an abelian group, and $f, g$ two maps from $X$ to $G$.

\begin{definition}\label{definition3.1}
A triplet $(X, f, g)$ is called a \emph{rotation system}, if
\begin{enumerate}
  \item $\forall x\in X, f(x)=g(u(x))$;
  \item $\forall x, y\in X, g(x)=g(x\ast y)$.
\end{enumerate}
\end{definition}

\begin{remark}
Note that a rotation system can be simplified as a finite GL-rack $X$ with a map $g: X\to G$ such that $g(x)=g(x\ast y)$ for any $x, y\in X$. On the other hand, if a rack $X$ is connected, i.e. for any $x, z\in X$, there exists an element $y\in X$ such that $x\ast y=z$, then both $f$ and $g$ are constant maps on $X$. It is well-known that any finite rack can be decomposed into the disjoint union of connected components. Thus $f, g$ are both constant on each components of $X$.
\end{remark}

\begin{lemma}\label{lemma3.3}
Let $(X, f, g)$ be a rotation system, then for any $x, y\in X$ we have
\begin{enumerate}
  \item $g(x)=f(d(x))$;
  \item $f(x)=f(x\ast y)$.
\end{enumerate}
\end{lemma}

\begin{proof}
According to the defintion of rotation system, one obtains
\begin{enumerate}
  \item $g(x)=g(ud(x\ast x))=g(ud(x)\ast x)=g(ud(x))=f(d(x))$;
  \item $f(x)=g(u(x))=g(u(x)\ast u(y))=g(u(x\ast y))=f(x\ast y)$.
\end{enumerate}
\end{proof}

For a given rotation system $R=(X, f, g)$ and a front diagram $D$ of a Legendrian knot $K$, let us fix a coloring $\rho\in\operatorname{Hom}(GLR_K, X)$ and use $S(D)$ to denote the set of all the cusps of $D$. Now we define a map $p: S(D)\to G$ as follows: 
\begin{itemize}
  \item if $s$ is an upward cusp depicted in Figure \ref{figure4}, we define $p(s)=f^{-1}(a)$;
  \item if $s$ is a downward cusp depicted in Figure \ref{figure4}, we define $p(s)=g(a)$.
\end{itemize}
Note that here $f^{-1}(a)$ denotes the inverse element of $f(a)$ in $G$. Now we can associate an element 
\begin{center}
$\Phi_R(D)=\sum\limits_{\rho\in\operatorname{Hom}(GLR_K, X)}\prod\limits_{s\in S(D)}p(s)\in\mathbb{Z}G$
\end{center}
to the front diagram $D$.

\begin{theorem}\label{theorem3.4}
The element $\Phi_R(D)$ does not depend on the choice of $D$, hence it is a Legendrian knot invariant.
\end{theorem}
\begin{proof}
It suffices to show that for a fixed coloring $\rho$, its contribution $\prod\limits_{s\in S(D)}p(s)\in G$ is preserved under Legendrian Reidemeister moves.
\begin{itemize}
  \item Legendrian Reidemeister move $\Omega_1$: according to Figure \ref{figure5}, in order to make $\prod\limits_{s\in S(D)}p(s)$ invariant under $\Omega_1$, $f$ and $g$ need to satisfy the following conditions
  \begin{center}
  $f^{-1}(d(x))g(x)=1=f^{-1}(x\ast x)g(u(x\ast x)), f^{-1}(d(x\ast x))g(x\ast x)=1=f^{-1}(x)g(u(x))$.
  \end{center}
  The first condition in Definition \ref{definition3.1} and the first condition in Lemma \ref{lemma3.3} ensure the four equalities above hold. Thus $\prod\limits_{s\in S(D)}p(s)$ is preserved under $\Omega_1$. 
   
  \begin{figure}[h]
  \centering
  \includegraphics{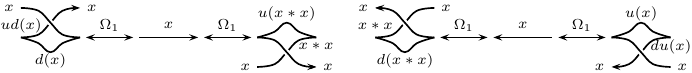}
  \caption{GL-rack coloring under Legendrian Reidemeister move $\Omega_1$}
  \label{figure5}
  \end{figure}
  
  \item Legendrian Reidemeister move $\Omega_2$: 
  Figure \ref{figure6} describes the effect of $\Omega_2$ on the coloring $\rho$. To ensure $\prod\limits_{s\in S(D)}p(s)$ is preserved under $\Omega_2$, it is required that
  \begin{center}
  $f^{-1}(x)=f^{-1}(x\ast y)$ and $g(x)=g(x\ast y)$.
  \end{center}
  These two requirements are nothing but the second condition in Definition \ref{definition3.1} and the second condition in Lemma \ref{lemma3.3}. For the other cases of $\Omega_2$, either the invariance of $\prod\limits_{s\in S(D)}p(s)$ holds automatically, either the required conditions are the same as above. It follows that the second Legendrian Reidemeister move $\Omega_2$ does not change $\prod\limits_{s\in S(D)}p(s)$.
  
  \begin{figure}[h]
  \centering
  \includegraphics{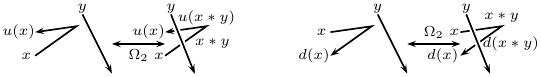}
  \caption{GL-rack coloring under Legendrian Reidemeister move $\Omega_2$}
  \label{figure6}
  \end{figure}
  
  \item Legendrian Reidemeister move $\Omega_3$: since there is no cusps involved in $\Omega_3$, there is nothing need to check in this case.
\end{itemize}
The proof is finished.
\end{proof}

The corollary below follows immediately from the definitions.

\begin{corollary}\label{corollary3.5}
Let $X$ be a finite GL-rack, $G=\mathbb{Z}$ the additive group of integers, then $R=(X, f, g)$ is a rotation system if we set $f(x)=g(x)=1$ for every $x\in X$. In this setting, for any Legendrian knot $K$, we have
\begin{center}
$\Phi_R(K)=\sum\limits_{\text{Col}_X(K)}2r(K)$.
\end{center}
Here $r(K)$ denotes the rotation number of $K$. In particular, if we choose the trivial GL-rack $(X=\{x\}, u=\operatorname{id}, d=\operatorname{id})$, then $\Phi_R(K)=2r(K)$.
\end{corollary}

\begin{figure}[h]
\centering
\includegraphics{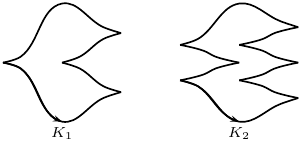}
\caption{Two Legendrian unknots}
\label{figure7}
\end{figure}

\begin{example}\label{example3.6}
Consider the two Legendrian unknots $K_1$ and $K_2$ in Figure \ref{figure7}, both of which have rotation number -1. Let $X=\{1, 2, 3, 4\}$ be a GL-rack, where the $\ast$ operation is defined as follows,
\begin{center}
$\begin{array}{c|cccc}
\ast & 1& 2& 3& 4\\ \hline
1& 1&1 &1 &1 \\
2& 2& 3& 3& 3\\
3& 3&4 & 4& 4\\
4& 4& 2& 2& 2\\
\end{array}$
\end{center}
and $u=(243)\in S_4, d=\operatorname{id}$. Let $G=\mathbb{Z}\oplus\mathbb{Z}$ be a free abelian group generated by $s$ and $t$. Setting $f(1)=g(1)=s$ and $f(i)=g(i)=t$ $(2\leq i\leq 4)$ makes the triplet $R=(X, f, g)$ into a rotation system. It is not difficult to find that $K_1$ admits four $X$-colorings and $K_2$ admits only one $X$-coloring. Direct calculation shows that $\Phi_R(K_1)=s^{-2}+3t^{-2}$ and $\Phi_R(K_2)=s^{-2}$.
\end{example}

In this example, the reason why $K_1$ and $K_2$ have different $\Phi$ invariants is because they have different coloring numbers. The next example shows that even if $K_1, K_2$ have the same coloring number, they still can be distinguished by enhanced rotation number invariants.

\begin{example}\label{example3.7}
Consider the set $X'=\{1, 2, 3, \cdots, 30\}$ equipped with 
\begin{center}
$u'=(123)(456)(789)(10~11~12)(13~14~15)(16~17~18~19~20)(21~22~23~24~25)(26~27~28~29~30)\in S_{30}$
\end{center}
and $d'=\operatorname{id}$, if we set $x\ast' y=u'^{-1}(x)$ for any $x, y\in X'$, then $(X', \ast', u', d')$ is a GL-rack. Choose the same abelian group $G$ as that in Example \ref{example3.6}, if we set 
\begin{center}
$f'(x)=g'(x)=s$ $(1\leq x\leq 15)$ and $f'(x)=g'(x)=t$ $(16\leq x\leq 30)$,
\end{center}
then the triplet $R'=(X', f', g')$ is a rotation system. We continue to consider the two Legendrian unknots illustrated in Figure \ref{figure7}, direct calculation shows that
\begin{center}
Col$_{X'}(K_1)=$Col$_{X'}(K_2)=15$, but $\Phi_{R'}(K_1)=15s^{-2}, \Phi_{R'}(K_2)=15t^{-2}$.
\end{center}
\end{example}

\section{An enhancement of the Thurston-Bennequin number}\label{section4}
Let $(X, \ast, u, d)$ be a finite GL-rack, $G$ an abelian group, and $f, g: X\to G$, $\phi: X\times X\to G$ be three maps.

\begin{definition}\label{definition4.1}
A quadruple $(X, f, g, \phi)$ is called a \emph{Thurston-Bennequin system}, if
\begin{enumerate}
\item $\forall x\in X, \phi^2(du(x), x)=f(x)g(u(x))=f(d(x))g(x)$;
\item $\forall x, y\in X, \phi^2(u(x), y)f(x\ast y)=\phi^2(x, y)f(x)$ and $\phi^2(d(x), y)g(x\ast y)=\phi^2(x, y)g(x)$;
\item $\forall x, y\in X, \phi^2(x, y)=\phi^2(x, u(y))=\phi^2(x, d(y))$;
\item $\forall x, y, z\in X, \phi^2(x, y)\phi^2(x\ast y, z)=\phi^2(x, z)\phi^2(x\ast z, y\ast z)$.
\end{enumerate}
\end{definition}

\begin{remark}
If $G$ contains no 2-torsion, then the fourth condition above is equivalent to the quandle 2-cocycle condition in \cite{CJKLS2003}, which makes the product of the contributions of the three crossing points involved in the third Reidemeister move invariant under the third Reidemeister move.
\end{remark}

\begin{lemma}\label{lemma4.3}
Let $(X, f, g, \phi)$ be a Thurston-Bennequin system, then for any $x, y\in X$, we have
\begin{center}
$\phi^2(x, x)=f(x\ast x)g(u(x\ast x))=f(d(x\ast x))g(x\ast x)$.
\end{center}
\end{lemma}
\begin{proof}
According to the second condition in Definition \ref{definition4.1}, one obtains
\begin{center}
$\phi^2(du(x), x)g(u(x)\ast x)=\phi^2(u(x), x)g(u(x))$.
\end{center}
Together with the first condition $\phi^2(du(x), x)=f(x)g(u(x))$, one obtains
\begin{center}
$f(x)g(u(x))g(u(x)\ast x)=\phi^2(u(x), x)g(u(x))\Rightarrow f(x)g(u(x)\ast x)=\phi^2(u(x), x)$.
\end{center}
On the other hand, the second condition in Definition \ref{definition4.1} also tells us that
\begin{center}
$\phi^2(u(x), x)f(x\ast x)=\phi^2(x, x)f(x)$.
\end{center}
It follows that
\begin{center}
$f(x)g(u(x)\ast x)f(x\ast x)=\phi^2(x, x)f(x)\Rightarrow g(u(x)\ast x)f(x\ast x)=\phi^2(x, x)$.
\end{center}
Recall that $u(x)\ast x=u(x\ast x)$, then we obtain $g(u(x\ast x))f(x\ast x)=\phi^2(x, x)$, as desired.

The other equality $\phi^2(x, x)=f(d(x\ast x))g(x\ast x)$ can be obtained in a similar way.
\end{proof}

\begin{remark}
We remark that Lemma \ref{lemma4.3} also can be proved by using the first and the third conditions in Definition \ref{definition4.1}, together with the fact that $du(x\ast x)=ud(x\ast x)=x$. More precisely,
\begin{center}
$\phi^2(x, x)=\phi^2(du(x\ast x), du(x\ast x))=\phi^2(du(x\ast x), x\ast x)=f(x\ast x)g(u(x\ast x))$.
\end{center}
Nevertheless, we are currently unable to show any of the four conditions in Definition \ref{definition4.1} is redundant.
\end{remark}

Now we explain how to use a given Thurston-Bennequin system to define an enhancement of the Thurston-Bennequin number. Suppose we are given a Thurston-Bennequin system $T=(X, f, g, \phi)$ and a front diagram $D$ of a Legendrian knot $K$, now we assign an element of $G$ to each cusp and crossing of $D$ as follows:
\begin{itemize}
\item for an upward cusp $s$ in Figure \ref{figure4}, we assign an element $q(s)=f^{-1}(a)$ to it;
\item for a downward cusp $s$ in Figure \ref{figure4}, we assign an element $q(s)=g^{-1}(a)$ to it;
\item for a crossing $c$ in Figure \ref{figure4}, we assign an element $q(c)=\phi^{2w(c)}(a, b)$ to it. Here $w(c)\in\{\pm1\}$ denotes the writhe of the crossing $c$.
\end{itemize}
Now let us consider the following element 
\begin{center}
$\Psi_T(D)=\sum\limits_{\rho\in\operatorname{Hom}(GLR_K, X)}\prod\limits_{s\in S(D)}q(s)\prod\limits_{c\in C(D)}q(c)\in\mathbb{Z}G$.
\end{center}
As before, here $S(D)$ denotes the set of cusps in $D$ and $C(D)$ denotes the set of crossings in $D$.

\begin{theorem}\label{theorem4.5}
The element $\Psi_T(D)$ in the group ring $\mathbb{Z}G$ does not depend on the choice of the front diagram $D$. Thus it defines an invariant of Legendrian knots.
\end{theorem}
\begin{proof}
It is sufficient to check that, for a fixed coloring $\rho\in\operatorname{Hom}(GLR_K, X)$, whether the associated contribution 
\begin{center}
$\prod\limits_{s\in S(D)}q(s)\prod\limits_{c\in C(D)}q(c)\in G$
\end{center}
is preserved under each Legendrian Reidemeister move. Let us check each Legendrian Reidemeister move one by one.
\begin{itemize}
  \item Legendrian Reidemeister move $\Omega_1$: consider the left diagram in Figure \ref{figure5}, the invariance of $\prod\limits_{s\in S(D)}q(s)\prod\limits_{c\in C(D)}q(c)$ requires the following condition to hold
  \begin{center}
  $\phi^2(ud(x), x)f^{-1}(d(x))g^{-1}(x)=1=\phi^2(x, x)f^{-1}(x\ast x)g^{-1}(u(x\ast x))$,
  \end{center}
  which is equivalent to
  \begin{center}
  $\phi^2(ud(x), x)=f(d(x))g(x)$ and $\phi^2(x, x)=f(x\ast x)g(u(x\ast x))$.
  \end{center}
  The first equality follows from the fact $ud(x)=du(x)$ (see Remark \ref{remark2.6}) and the first condition of Definition \ref{definition4.1}, and the second equality follows from Lemma \ref{lemma4.3}. For the right diagram in Figure \ref{figure5}, we need the following equalities to hold
  \begin{center}
  $\phi^2(x, x)=f(d(x\ast x))g(x\ast x)$ and $\phi^2(du(x), x)=f(x)g(u(x))$.
  \end{center}
  Lemma \ref{lemma4.3} and the first condition of Definition \ref{definition4.1} ensure that both conditions are satisfied. Thus $\prod\limits_{s\in S(D)}q(s)\prod\limits_{c\in C(D)}q(c)$ is invariant under $\Omega_1$.
  \item Legendrian Reidemeister move $\Omega_2$: first let us consider the two cases of $\Omega_2$ illustrated in Figure \ref{figure6}. In order to make $\prod\limits_{s\in S(D)}q(s)\prod\limits_{c\in C(D)}q(c)$ invariant under $\Omega_2$, we need the following two conditions to hold
  \begin{center}
  $f^{-1}(x)=f^{-1}(x\ast y)\phi^2(x, y)\phi^{-2}(u(x), y)$ and $g^{-1}(x)=g^{-1}(x\ast y)\phi^2(x, y)\phi^{-2}(d(x), y)$.
  \end{center}
  These are nothing but the second condition of Definition \ref{definition4.1}. Next we need to consider another two cases of $\Omega_2$, see Figure \ref{figure8}. One observes that if we need to make $\prod\limits_{s\in S(D)}q(s)\prod\limits_{c\in C(D)}q(c)$ invariant under the two $\Omega_2$ moves depicted in Figure \ref{figure8}, it is required that 
  \begin{center}
  $f^{-1}(x)=f^{-1}(x)\phi^2(y, x)\phi^{-2}(y, u(x))$ and $g^{-1}(x)=g^{-1}(x)\phi^2(y, x)\phi^{-2}(y, d(x))$.
  \end{center}  
  There are guaranteed by the third condition of Definition \ref{definition4.1}. All required conditions deduced from other cases of $\Omega_2$ are implied by those obtained from the four cases discussed above.
  
  \begin{figure}[h]
  \centering
  \includegraphics{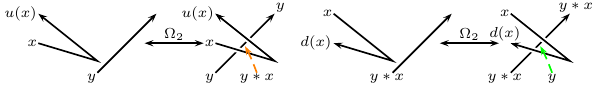}
  \caption{Another two cases of $\Omega_2$}
  \label{figure8}
  \end{figure}
  
  \item Legendrian Reidemeister move $\Omega_3$: there is no cusps involved in $\Omega_3$, thus the required condition coincides with the quandle 2-cocycle condition, except that each $\phi$ is replaced by its square. This is the fourth condition of Definition \ref{definition4.1}.
\end{itemize}
Now we have checked that $\prod\limits_{s\in S(D)}q(s)\prod\limits_{c\in C(D)}q(c)$ is preserved by each Legendrian Reidemeister move, the proof is completed.
\end{proof}

The following corollary shows that the Thurston-Bennequin number can be recovered from $\Psi_T(K)$ for some special choice of Thurston-Bennequin system.

\begin{corollary}\label{corollary4.6}
Let $X$ be a finite GL-rack, $G=\mathbb{Z}$ the additive group of integers, then $T=(X, f, g, \phi)$ is a Thurston-Bennequin system if we set $f(x)=g(x)=\phi(x, y)=1$ for every $x, y\in X$. In this setting, for any Legendrian knot $K$, we have
\begin{center}
$\Psi_T(K)=\sum\limits_{\text{Col}_X(K)}2tb(K)$.
\end{center}
Here $tb(K)$ denotes the Thurston-Bennequin number of $K$. In particular, if we choose the trivial GL-rack $(X=\{x\}, u=\operatorname{id}, d=\operatorname{id})$, then $\Psi_T(K)=2tb(K)$.
\end{corollary}

\begin{figure}[h]
\centering
\includegraphics{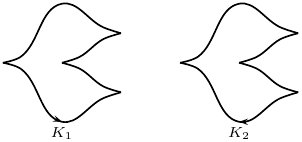}
\caption{Legendrian unknots $K_1$ and $K_2$}
\label{figure9}
\end{figure}

\begin{example}\label{example4.7}
Consider the two Legendrian unknots $K_1$ and $K_2$ described in Figure \ref{figure9}. Both of them have Thurston-Bennequin number -2. Let $X=\{1, 2, 3\}$ equipped with trivial rack structure, i.e. $x\ast y=x$ for any $x, y\in X$. In order to make it into a GL-rack, we set $u=d=(23)$. Now suppose $G=\mathbb{Z}\oplus\mathbb{Z}\oplus\mathbb{Z}$, which is generated by $x, y, z$. We define 
\begin{center}
$f(1)=x, f(2)=y, f(3)=z, g(1)=x^{-1}, g(2)=z^{-1}, g(3)=y^{-1}$ and $\phi(x, y)=1$ $(\forall x, y\in X)$.
\end{center}
Now $T=(X, f, g, \phi)$ is a Thurston-Bennequin system. Direct calculation shows that both of them admit three $X$-colorings and
\begin{center}
$\Psi_T(K_1)=x^{-2}+2y^{-1}z^{-1}$ and $\Psi_T(K_2)=x^2+2yz$.
\end{center}
\end{example}

\begin{figure}[h]
\centering
\includegraphics{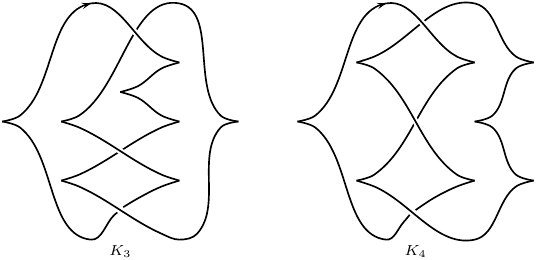}
\caption{Legendrian trefoil knots $K_3$ and $K_4$}
\label{figure10}
\end{figure}

\begin{example}\label{example4.8}
Consider the two Legendrian trefoil knots $K_3$ and $K_4$ illustrated in Figure \ref{figure10} and the same trivial rack $X=\{1, 2, 3\}$ in Example \ref{example4.7}. Now we make $(X, \ast, u, d)$ into a GL-rack by setting $u=d=\operatorname{id}_X$. Let $G=<\omega|\omega^3=1>=\{1, \omega, \omega^2\}$ and the three maps $f, g, \phi$ are defined as
\begin{center}
$f(1)=f(2)=\omega^2, f(3)=\omega, g(1)=\omega, g(2)=g(3)=1$,
\end{center}
and
\begin{center}
$\phi(1, x)=1, \phi(2, x)=\omega, \phi(3, x)=\omega^2$ $(\forall x\in X)$.
\end{center}
Since the GL-rack is trivial, both $K_3$ and $K_4$ admit three $X$-colorings. Direct calculation shows that
\begin{center}
$\Psi_T(K_3)=2\omega^2+\omega$ and $\Psi_T(K_4)=1+\omega+\omega^2$.
\end{center}
\end{example}

\section{Some further discussions}\label{section5}
In this section, we discuss some relations between $\Phi_R(K), \Psi_T(K)$ and the classical invariants of Legendrian knots. In particular, we are interested in when our newly defined enhancement of the rotation number or the enhancement of the Thurston-Bennequin number yields an essential strengthening.

\subsection{Basic properties of $\Phi_R(K)$}\label{subsection5.1}
In Example \ref{example3.6}, we list two Legendrian knots with the same rotation number but distinct enhancements. It is not difficult to see that the GL-rack $X$ used in Example \ref{example3.6} can be decomposed into the disjoint union of two GL-racks $\{1\}\cup\{2, 3, 4\}$. The following proposition explains the reason why it must be decomposable.

\begin{proposition}\label{proposition5.1}
Let $(X, \ast, u, d)$ be a GL-rack which can not be decomposed into the disjoint union of two proper sub-GL-racks, then for any rotation system $R=(X, f, g)$ and any Legendrian knot $K$, each coloring $\rho\in\operatorname{Hom}(GLR_K, X)$ provides the same contribution to $\Phi_R(K)$.
\end{proposition}
\begin{proof}
We proceed by cases according to whether $r(K)=0$.
\begin{enumerate}
\item If $r(K)\neq0$, for any $x\in X$, let us use $O_x$ to denote the orbit of $x$ under the operation $\ast$. More precisely, 
\begin{center}
$O_x=\{x'\in X|x'=(\cdots((x\ast^{\varepsilon_1}y_1)\ast^{\varepsilon_2}y_2)\cdots)\ast^{\varepsilon_k}y_k, y_i\in X, \varepsilon_i\in\{\pm1\}, k\geq0\}$.
\end{center}
Now $X$ can be written as the disjoint union of some $O_x$, and each $(O_x, \ast)$ is obviously a sub-rack of $(X, \ast)$. Recall that $u(x\ast y)=u(x)\ast y$ and $d(x\ast y)=d(x)\ast y$ (see Definition \ref{definition2.5}), it follows that $u(O_x)=O_{u(x)}$ and $d(O_x)=O_{d(x)}$. Thus, $u$ and $d$ induce two permutations on the set $\{O_x|x\in X\}$. Let us still use $u$ and $d$ to denote them. We claim that both $u$ and $d$ are full permutations on $\{O_x|x\in X\}$. Actually, if $u$ is not a full permutation on $\{O_x|x\in X\}$, then there exists a proper subset $X'\subset X$ such that $X'=\cup_{x\in I} O_x$ and $u$ is a full permutation on $\{O_x\}_{x\in I}$. Since $du(x\ast x)=x$, $u(x\ast x)=u(x)\ast x\in O_{u(x)}$ and $x\in O_x$, together with $d(O_x)=O_{d(x)}$, one observes that $d(O_{u(x)})=O_x$, thus $d$ is also a full permutation on $\{O_x\}_{x\in I}$. It follows that $(X', \ast, u, d)$ is a proper sub-GL-rack of $(X, \ast, u, d)$, which contradicts with the assumption that $(X, \ast, u, d)$ is indecomposable. We conclude that both $u$ and $d$ are full permutations on $\{O_x\}_{x\in I}$.

Without loss of generality, we assume that there are totally $k$ orbits, say $\{O_1, \cdots, O_k\}$, and 
\begin{center}
$u(O_1)=O_2, \cdots, u(O_{k-1})=O_k, u(O_k)=O_1$, $d(O_k)=O_{k-1}, \cdots, d(O_2)=O_1, d(O_1)=O_k$. 
\end{center}
Let $R=(X, f, g)$ be a rotation system, since $f(x)=f(x\ast y), g(x)=g(x\ast y)$, it follows that $f(x)=f(y)$ and $g(x)=g(y)$ if $x, y\in O_i$ $(1\leq i\leq k)$. Suppose $g(x)=a_i$ if $x\in O_i$. Recall that $f(x)=g(u(x))$, it follows that $f(x)=a_{i+1}$ if $x\in O_i$ $(1\leq i\leq k-1)$ and $f(x)=a_1$ if $x\in O_k$.

Let $D$ be a front diagram of $K$, instead of assigning elements of $X$ to arcs of $D$, we may regard $\rho$ as assigning an orbit $O_i$ $(1\leq i\leq k)$ to each arc, which has no effect on our calculation of the contribution of $\rho$ to $\Phi_R(K)$. According to our discussion above, if an arc is colored by $O_i$, then 
\begin{itemize}
\item the next arc is also colored by $O_i$, if they are separated by a crossing;
\item the next arc is colored by $O_{i+1}$, if they are separated by an upward cusp;
\item the next arc is colored by $O_{i-1}$, if they are separated by a downward cusp.
\end{itemize}
It follows immediately that $k|2r(K)$ since when we traverse the front diagram $D$ and return to the initial arc, the color should also return to the original color. In particular, all orbits $O_1, \cdots, O_k$ are used by the coloring $\rho$, otherwise we obtain $u(D)=d(D)$, which contradicts with the assumption that $r(K)\neq0$.

Let us use $u_i$ to denote the number of upward cusps with the upper arc colored by $O_i$, and use $d_i$ to denote the number of downward cusps with the upper arc colored by $O_i$. Due to the fact that the number of cusps turning $O_i$ into $O_{i+1}$ or $O_{i-1}$ should be equal to the number of cusps that turn $O_{i+1}$ or $O_{i-1}$ into $O_i$, we have $u_{i+1}+d_i=u_i+d_{i+1}$, which means $d_i-u_i$ $(1\leq i\leq k)$ is a constant. On the other hand, since 
\begin{center}
$\sum\limits_{i=1}^k(d_i-u_i)=d(D)-u(D)=2r(K)$,
\end{center}
it follows that $d_i-u_i=\frac{2r(K)}{k}$ $(1\leq i\leq k)$. 

Now the the contribution of $\rho$ to $\Phi_R(K)$ can be written as
\begin{center}
$\prod\limits_{s\in S(D)}p(s)=\prod\limits_{i=1}^kg^{d_i}(O_i)f^{-u_i}(O_{i-1})=\prod\limits_{i=1}^ka_i^{d_i}a_i^{-u_i}=\prod\limits_{i=1}^ka_i^{\frac{2r(K)}{k}}$.
\end{center}
Essentially speaking, $\Phi_R(K)$ contains precisely the information of Col$_X(K)$ and $r(K)$ in this setting.
\item If $r(K)=0$, then for any front diagram $D$ of $K$, we have $u(D)=d(D)$. According to the discussion above, it suffices to color each arc of $D$ with an orbit $O_i$. Choose an arc whose two endpoints are an upward cusp and a downward cusp. Assume these three arcs are colored by $O_{i-1}, O_i$ and $O_{i-1}$, then these two cusps make the contributions $f^{-1}(O_{i-1})g(O_i)=1$ to $\Phi_R(K)$. Now let us remove these two cusps to obtain a new front diagram $D'$, note that we may add one new crossing to $D'$ if necessary. This operation has no effect on $\Phi_R(K)$ and the new front diagram $D'$ still has zero rotation number. By induction, it suffices to consider a front diagram with only two cusps. The result follows immediately.
\end{enumerate}
\end{proof}

Example \ref{example3.7} shows that sometimes $\Phi_R(K)$ may contain some additional information beyond the coloring number and rotation number. The following proposition explains the principle behind the construction of the GL-rack in Example \ref{example3.7}. The rotation number zero case is excluded due to the discussion of the second case above.

\begin{proposition}\label{proposition5.2}
Let $K_1$ and $K_2$ be two Legendrian knots with the same nonzero rotation number but distinct Thurston-Bennequin numbers, then there exists a rotation system $R=(W, f, g)$ such that $\text{Col}_W(K_1)=\text{Col}_W(K_2)$ but $\Phi_R(K_1)\neq\Phi_R(K_2)$.
\end{proposition}
\begin{proof}
Choose a front diagram $D_1$ of $K_1$, a front diagram $D_2$ of $K_2$, and a positive integer $k$ such that $n_1=|(2k-1)r(K_1)+tb(K_1)|$ and $n_2=|(2k-1)r(K_2)+tb(K_2)|$ are not multiples of each other. Such $k$ exists because $r(K_1)=r(K_2)$ but $tb(K_1)\neq tb(K_2)$. Define $X=\{1, \cdots, n_1\}$ equipped with the operation $x\ast y=x+1$ $(\text{mod }n_1)$, and $u(x)=x-k$ $(\text{mod }n_1)$, $d(x)=x+k-1$ $(\text{mod }n_1)$. Then $(X, \ast, u, d)$ is a permutation GL-rack mentioned in Example \ref{example2.7}. By replacing $n_1$ with $n_2$, one obtains another permutation GL-rack $(Y, \ast', u', d')$.

Consider an $X$-coloring of $D_1$, it is easy to notice that such a coloring exists if and only if 
\begin{center}
$w(D_1)-ku(D_1)+(k-1)d(D_1)=0$ $(\text{mod }n_1)$,
\end{center}
which is equivalent to
\begin{center}
$(w(D_1)-\frac{u(D_1)+d(D_1)}{2})+(2k-1)\frac{d(D_1)-u(D_1)}{2}=tb(K_1)+(2k-1)r(K_1)=0$ $(\text{mod }n_1)$,
\end{center}
which always holds. It follows that Col$_{X}(K_1)=n_1$ and similarly Col$_{Y}(K_2)=n_2$. Note that neither $n_1$ divides $n_2$ nor $n_2$ divides $n_1$, one concludes that Col$_{Y}(K_1)=0$ and Col$_{X}(K_2)=0$.

Now let us construct the desired rotation system. Let $W=\bigsqcup\limits_{i=1}^{n_2}X_i\bigsqcup\limits_{j=1}^{n_1}Y_j$, where each $X_i$ is a copy of $X$ and each $Y_i$ is a copy of $Y$. Consider the full permutation $\sigma$ on $W$ which restricts on $X_i$ gives $(1~2~\cdots~n_1)$ and restricts on $Y_j$ gives $(1~2~\cdots~n_2)$. Setting $x\ast_W y=\sigma(x), u_W(x)=\sigma^{-k}(x)$ and $d_W(x)=\sigma^{k-1}(x)$ makes $(W, \ast_W, u_W, d_W)$ into a permutation GL-rack. Obviously, both $X_i$ $(1\leq i\leq n_2)$ and $Y_j$ $(1\leq j\leq n_1)$ are proper sub-GL-racks of $W$. Let $G$ denote the free abelian group generated by $s$ and $t$. We set $f(x)=g(x)=s$ if $x\in X_i$ $(1\leq i\leq n_2)$ and $f(y)=g(y)=t$ if $y\in Y_j$ $(1\leq j\leq n_1)$. Then $R=(W, f, g)$ is a rotation system and Col$_W(K_1)=$Col$_W(K_2)=n_1n_2$. However, direct calculation shows that $\Phi_R(K_1)=n_1n_2s^{2r(K_1)}$ but $\Phi_R(K_2)=n_1n_2t^{2r(K_2)}$. Since $r(K_1)=r(K_2)\neq0$, we have $\Phi_R(K_1)\neq\Phi_R(K_2)$.
\end{proof}

An important problem in Legendrian knot theory is to distinguish Legendrian knots with the same classical invariants. Unfortunately, $\Phi_R(K)$ is incapable of solving this problem.

\begin{proposition}\label{proposition5.3}
Let $K_1$ and $K_2$ be two Legendrian knots with the same classical invariants, then for any rotation system $R=(X, f, g)$, we have $\Phi_R(K_1)=\Phi_R(K_2)$.
\end{proposition}
\begin{proof}
Let $D_1$ be a front diagram of $K_1$ and $\rho$ a $X$-coloring of $D_1$. Consider an arc of $D_1$, assume it is colored by $x\in X$. Take a positive stabilization and a negative stabilization to this arc, Figure \ref{figure11} shows the local change of the coloring induced by this operation. 

\begin{figure}[h]
\centering
\includegraphics{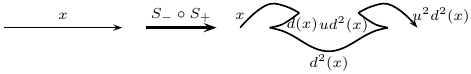}
\caption{A composition of $S_+$ and $S_-$}
\label{figure11}
\end{figure}

Now the color of the rightmost arc is $u^2d^2(x)$, instead of $x$. Since $u(x)\ast y=u(x\ast y), d(x)\ast y=d(x\ast y)$ and $du(x)=ud(x)$, it is easy to see that when we go back to the leftmost arc, the new color is $u^2d^2(x)$. Since $u^2d^2$ is a rack automorphism on $X$ (see Remark \ref{remark2.6}), $u^2d^2$ can be considered as an element in the symmetric group $S_{|X|}$. In order to make the newly obtained coloring still an $X$-coloring, let us denote the order of $u^2d^2$ in $S_{|X|}$ by $N$. Then $u^{2N}d^{2N}(x)=x$, which means that applying $N$ positive stabilizations and $N$ negative stabilizations ensures that $\rho$ remains an $X$-coloring. 

Since $K_1$ and $K_2$ have the same topological knot type, thanks to \cite[Theorem 4.4]{FT1997}, after some stabilizations they become the same Legendrian knot. On the other hand, since $r(K_1)=r(K_2)$ and $tb(K_1)=tb(K_2)$, it follows that the numbers of positive stabilizations and the numbers of negative stabilizations applied to $K_1$ and $K_2$ must be equivalent, respectively. Choose an integer $k$ such that $kN$ is greater than either of them, therefore $S_-^{kN}\circ S_+^{kN}(K_1)$ and $S_-^{kN}\circ S_+^{kN}(K_2)$ are Legendrian isotopic.

Consider the contribution coming from the four cusps in Figure \ref{figure11} to $\Phi_R(K_1)$, which is equal to
\begin{center}
$g(x)g(d(x))f^{-1}(d^2(x))f^{-1}(ud^2(x))=g(x)g(d(x))g^{-1}(d(x))g^{-1}(ud(x))=g(x)g^{-1}(x)=1$.
\end{center}
The penultimate equality holds because $g(ud(x))=g(x)$, see the proof of Lemma \ref{lemma3.3}. On the other hand, since $f(u^2d^2(x))=f(x)$ and $g(u^2d^2(x))=g(x)$, the contribution comes from other cusps is preserved under the composition of one positive stabilization and a negative stabilization. It follows that
\begin{center}
$\Phi_R(K_1)=\Phi_R(S_-^{kN}\circ S_+^{kN}(K_1))=\Phi_R(S_-^{kN}\circ S_+^{kN}(K_2))=\Phi_R(K_2)$.
\end{center}
The proof is finished.
\end{proof}

\subsection{Basic properties of $\Psi_R(K)$}\label{subsection5.2}
As an analogous of Proposition \ref{proposition5.2}, for the enhancement of the Thurston-Bennequin number we have the following result.

\begin{proposition}\label{proposition5.4}
Let $K_1$ and $K_2$ be two Legendrian knots with the same Thurston-Bennequin number but distinct rotation numbers, then there exists a Thurston-Bennequin system $T=(X, f, g, \phi)$ such that $\text{Col}_X(K_1)=\text{Col}_X(K_2)$ but $\Psi_T(K_1)\neq\Psi_T(K_2)$.
\end{proposition}
\begin{proof}
The construction of the desired Thurston-Bennequin system is much simpler than the rotation system constructed in Proposition \ref{proposition5.2}. Let $X=\{x\}$ be a trivial GL-rack and $G$ the free abelian group generated by $t$. We define $f(x)=t, g(x)=t^{-1}$ and $\phi(x, x)=1$, then $T=(X, f, g, \phi)$ is a Thurston-Bennequin system. Let $D_i$ be a front diagram of $K_i$ $(i=1, 2)$. Obviously, $\text{Col}_X(K_1)=\text{Col}_X(K_2)=1$, since $X$ is trivial. On the other hand, since $r(K_1)\neq r(K_2)$, it is easy to find that
\begin{center}
$\Psi_T(K_1)=t^{-u(D_1)}t^{d(D_1)}=t^{2r(K_1)}\neq\Psi_T(K_2)=t^{-u(D_2)}t^{d(D_2)}=t^{2r(K_2)}$.
\end{center}
This finishes the proof.
\end{proof}

Due to the existence of the quandle 2-cocycle $\phi$, at present we can not obtain a result similar to Proposition \ref{proposition5.3}. As we mentioned before, it is a challenging problem in Legendrian knot theory to distinguish two Legendrian knots with the same classical invariants. The first pair of Legendrian knots which share the same classical invariants but are not Legendrian isotopic were distinguished in \cite{Che2002} by using differential graded algebra. It was shown in \cite[Remark 4.11]{KSS2026} that these two Chekanov knots have isomorphic fundamental GL-racks. By distinguishing left cusps and right cusps, the notion of GL-rack was extended by Kimura to the so-called 4-Legendrian rack. Even for this more general algebraic structure, one cannot use it to distinguish Chekanov knots. It is conjectured that fundamental GL-rack (or fundamental 4-Legendrian rack) contains exactly the same information as the classical invariants. It is an important problem to clarify the relation between the fundamental GL-rack (or the more general fundamental 4-Legendrian rack) and classical invariants. The reader is referred to \cite{CH2025,CH2026,TW2027} for some recent progresses. An interesting question is whether the enhancement of the Thurston-Bennequin number can be used to distinguish Legendrian knots with the same classical invariants.

\subsection{General construction}\label{subsection5.3}
At the end of this paper, we propose a more general construction of enhancements of the rotation number and enhancements of the Thurston-Bennequin number. The main idea is to assign a weight to each cusp and crossing of a front diagram, which makes the rotation number and Thurston-Bennequin number into weighted sums.

\begin{itemize}
\item Enhancements of $r(K)$: as before, let us use $S(D)$ to denote the set of all cusps of a front diagram $D$. A \emph{rotation assignment} $p$ is a map from $S(D)$ to a fixed set $A$ such that
\begin{enumerate}
\item if $s_1$ and $s_2$ are the two cusps involved in $\Omega_1$, we require that $p(s_1)=p(s_2)$;
\item for the cusp $s$ involved in $\Omega_2$, we require that $p(s)$ is preserved by $\Omega_2$;
\item $p(s)$ is preserved by $\Omega_i$ $(i=1, 2)$ for any cusp $s$ not involved in $\Omega_i$. 
\end{enumerate}
With a given rotation assignment $p$, we define the formal sum 
\begin{center}
$R(D)=\sum\limits_{\text{downward }s\in S(D)}t^{p(s)}-\sum\limits_{\text{upward }s\in S(D)}t^{p(s)}$.
\end{center}
The requirements in the definition of rotation assignment ensure that $R(D)$ is a Legendrian knot invariant. If we choose $A=\mathbb{Z}$, then $R(D)\in\mathbb{Z}[t^{\pm1}]$. In particular, $R(K)=2r(K)$ when $t=1$.

\item Enhancements of $tb(K)$: let $G$ be an abelian group. We say a map $q: C(D)\cup S(D)\to G$ is a \emph{Thurston-Bennequin assignment}, if 
\begin{enumerate}
\item $c$ and $s_1, s_2$ are the crossing and two cusps involved in $\Omega_1$, then 
\begin{center}
$2w(c)q(c)-q(s_1)-q(s_2)=0$;
\end{center}
\item $s$ is the cusp in the left front diagram in either the left case or the right case in Figure \ref{figure6} and $s', c_1, c_2$ are the cusp and two newly appeared crossings in the right front diagram, then it is required that
\begin{center}
$-q(s)=2w(c_1)q(c_1)+2w(c_2)q(c_2)-q(s')$;
\end{center}
\item $c_1, c_2, c_3$ are the three crossings involved in $\Omega_3$, we require that $\sum\limits_{i=1}^32w(c_i)q(c_i)$ is preserved by $\Omega_3$;
\item for any crossing $c$ or cusp $s$ not involved in $\Omega_i$ $(i=1, 2, 3)$, $q(c)$ and $q(s)$ are both invariant under $\Omega_i$.
\end{enumerate}
With a given Thurston-Bennequin assignment $q$, let us consider the following element
\begin{center}
$TB(D)=\sum\limits_{c\in C(D)}2w(c)q(c)-\sum\limits_{s\in S(D)}q(s)\in G$.
\end{center}
\end{itemize}
The requirements in the definition of Thurston-Bennequin assignment guarantee that $TB(D)$ does not depend on the choice of the front diagram and hence it defines a Legendrian knot invariant. In particular, if we choose $G=\mathbb{Z}$ and set $q(s)=q(c)=1$, then $TB(K)=2tb(K)$. 

The discussions in Sections \ref{section3} and Section \ref{section4} may be regarded as concrete realizations of the above constructions. Constructing other concrete realizations of rotation assignment or Thurston-Bennequin assignment is an interesting topic worthy of further investigation in future work.

\section*{Acknowledgements}
Zhiyun Cheng was supported by the NSFC grant 12371065. No artificial intelligence tools were used in the preparation of this paper.

\end{document}